\documentclass[11pt]{article}
\usepackage{prelude}

\title{Simplified Analysis of Random \texorpdfstring{$k$}{k}-Out Subgraphs}
\author{Amit Chakrabarti%
  \thanks{Department of Computer Science, Dartmouth College. 
  Supported by the National Science Foundation under award 2521578.}%
}

\begin{document}
\maketitle
\vspace{-0.5em}

\begin{abstract}
  \noindent An influential result of Holm, King, Thorup, Zamir, and Zwick
  (FOCS,~2019) says that a random $k$-out subgraph of a simple $n$-vertex
  graph leaves $O(n/k)$ inter-component edges in expectation, for all $k \ge c
  \log n$ with $c$ large enough. I give a short proof of this result with
  small, explicit constants.
\end{abstract}

\section{Introduction}

A \emph{$k$-out subgraph} of a (simple) graph $G = (V,E)$ is a random subgraph
$H$ on $V$ obtained by choosing, at each vertex $v$, independently, a
uniformly random subset of $\min\{k,d(v)\}$ incident edges, where $d(v)$
denotes the degree of $v$. Define an edge of $G$ to be \emph{crossing} for $H$
if it joins distinct connected components of $H$. Let $Z(H)$ denote the number
of such crossing edges.

\begin{thm} \label{thm:main}
  With $G$ and $H$ as above, $n = |V(G)|$, and $k > \ell = \ceil{\log_{3/2}
  n}$, we have $\EE Z(H) < n/(k-\ell)$. In particular, $n \ge 2$ and $k \ge
  2\ell$ imply $\EE Z(H) < 2n/k$.
\end{thm}

This recovers the main theorem of \cite{HolmKTZZ19}, which says that there
exist universal constants $b, c$ such that $k \ge c \log n$ implies $\EE Z(H)
\le bn/k$ (their implicit constants are large).  This result has been
influential, thanks to several algorithmic applications~\cite{DhulipalaHS21,
AddankiMM22, AssadiCK21, BodwinF24, HongDS20} and related
work~\cite{GhaffariNT20, Robinson23, RobinsonT26edge, RobinsonT26poly}. The
original proof of the result used a lengthy case analysis after changing the
law of the random subgraph to one where each vertex $v$ chooses
$\min\{k,d(v)\}$ incident edges \emph{in expectation}. The proof below is
short, direct, and arguably easier to teach than the original.

The authors of \cite{HolmKTZZ19} conjectured that the bound $\EE Z(H) =
O(n/k)$ should hold under much milder conditions and speculated that $k \ge 2$
should suffice. Such a result has been reported very recently in
\cite{ChenC26}, though with a much more intricate proof. Please see
\cite{ChenC26} for a discussion of several applications of the original result
of \cite{HolmKTZZ19} and of the significance of the resolution of the $2$-out
subgraph conjecture. 

\paragraph{AI Use Declaration.} The proof in this article was discovered
through interactions with GPT-6.2-Astra while working on a project that uses
the results of \cite{HolmKTZZ19}. As such, I do not claim intellectual credit
for this proof. I have rewritten the proof in my own words and preferred
style.

\section{Proof of the Theorem}

Throughout, $F$ is a spanning subgraph of $G$, $\cC(F)$ denotes its set of
components, and $Z(F)$ the number of edges of $G$ that are crossing for $F$.
Vertex degrees are always with respect to $G$.  Start with $F$ being the empty
graph $F_0 = (V, \varnothing)$ and evolve $F$ by adding edges from $G$ one by
one. Being crossing is monotone in $F$, so $F' \supseteq F \Rightarrow Z(F')
\le Z(F)$.  The proof is based on analyzing the drop in the following
\emph{potential}\footnote{This same potential is used in \cite{ChenC26}, but
in a different way, based on a ``switching'' technique.} of $F$:
\[
  \Phi(F) := \sum_{A \in \cC(F)} D(A) \,, \quad\text{where }
  D(A) := \max_{u \in A} d(u) \,.
\]
Each term $D(A)$ in the above sum, being the degree of a specific vertex in
$A$, counts some edges that are crossing for $F$ and fewer than $|A|$ edges
internal to $A$. The sum counts each of the $Z(F)$ crossing edges at most
twice, while $\sum_A |A| = n$.  Thus,
\begin{align} \label{eq:phi-upper-bd}
  \Phi(F) \le 2 Z(F) + n \,.
\end{align}

Assign each edge of $G$ to its lower-degree endpoint, breaking ties
arbitrarily. Notice that when an edge $e$, assigned to $v$, is added to $F$,
this changes $\Phi$ iff $e$ joins distinct components $A, B$ (say), in which
case $\Phi$ drops by exactly $\min\{D(A),D(B)\} \ge d(v)$. 

We evolve $F$ as follows. Define \emph{pinging} a vertex $v$ to be the
operation of picking one of $v$'s incident edges uniformly at random
(independent of the history) and adding the edge to $F$ if not already
present. A \emph{round} consists of pinging every non-isolated vertex, one at
a time, in some fixed order. Let $F_r$ be the state of $F$ at the end of round
$r$ and put $\Phi_r = \Phi(F_r)$. Note that $F_k$ can be coupled as a
subgraph\footnote{Formally, in $F_k$, each vertex $v$ has independently picked
a set $S_v$ of at most $d'(v) := \min\{k,d(v)\}$ incident edges that is
uniformly distributed given $|S_v|$.  Extending $S_v$ to a uniformly random
superset of exactly $d'(v)$ edges gives a coupling with $F_k \subseteq H$.} of
the random $k$-out subgraph $H$.

Focus on round $r$. Just before pinging $v$, mark all $z_v$ edges assigned to
$v$ that are currently crossing for $F$. Conditioned on the history, each
marked edge is picked with probability $1/d(v)$ and, if picked, causes $\Phi$
to drop by at least $d(v)$. Thus, the conditional expected decrease in $\Phi$
is at least $z_v$.  Every edge crossing for $F_r$ was surely crossing when its
assigned endpoint was pinged, so it was marked during the round. Therefore,
\begin{align} \label{eq:phi-drop-per-round}
    \EE(\Phi_{r-1}-\Phi_r)
    \ge \sum_v\EE z_v
    \ge \EE Z(F_r)
    \ge \frac{\EE\Phi_r - n}{2} \,,
\end{align}
where the last step uses~\eqref{eq:phi-upper-bd}.
Rearranging~\eqref{eq:phi-drop-per-round} gives $\EE\Phi_r - n \le
(2/3)(\EE\Phi_{r-1} - n)$; iterating this gives $\EE\Phi_r - n \le
(2/3)^r(\EE\Phi_0 - n)$.  Using $\ell = \ceil{\log_{3/2} n}$ and $\Phi_0 =
2|E| \le n\Delta$, where $\Delta = \max_{u \in V} d(u)$,
\begin{align} \label{eq:exp-phi-upper-bd}
  \EE\Phi_\ell < n + (2/3)^\ell \EE\Phi_0 \le n + \Delta \,.
\end{align}

For all $r \le k$, $F_r$ is a subgraph of $H$. By monotonicity, we have $\EE
Z(H) \le \EE Z(F_r)$ and by~\eqref{eq:phi-drop-per-round}, we have $\EE Z(F_r)
\le \EE(\Phi_{r-1}-\Phi_r)$.  Moreover, we always have $\Phi(F) \ge \Delta$,
since the component containing a maximum-degree vertex contributes $\Delta$ to
the sum defining $\Phi$.  Putting these things together,
\[
     (k-\ell)\EE Z(H)
     \le \sum_{r=\ell+1}^k \EE(\Phi_{r-1}-\Phi_r)
     = \EE(\Phi_\ell - \Phi_k) 
     < (n + \Delta) - \Delta \,,
\]
where the final step also uses~\eqref{eq:exp-phi-upper-bd}.  Rearranging this
inequality proves the theorem.

\small
\bibliographystyle{alpha}
\bibliography{kout}

\end{document}